\documentclass[11pt]{amsart}
\usepackage{geometry}
\usepackage[T1]{fontenc}
\usepackage[utf8]{inputenc}
\usepackage[english]{babel}
\usepackage{lmodern}
\usepackage[expansion=false]{microtype}
\usepackage{amsmath,amssymb,amsthm}
\usepackage[hypertexnames=false]{hyperref}
\usepackage{enumitem}

\theoremstyle{plain}
\newtheorem{theorem}{Theorem}[section]
\newtheorem{lemma}[theorem]{Lemma}
\newtheorem{proposition}[theorem]{Proposition}
\newtheorem{corollary}[theorem]{Corollary}
\newtheorem*{introthm}{Theorem A}
\newtheorem*{introsecond}{Theorem B}
\theoremstyle{definition}
\newtheorem{definition}[theorem]{Definition}
\newtheorem{remark}[theorem]{Remark}
\newtheorem{example}[theorem]{Example}

\newcommand{\C}{\mathbb{C}}
\newcommand{\PP}{\mathbb{P}}
\newcommand{\Z}{\mathbb{Z}}

\newcommand{\EE}{\mathbb{E}}
\newcommand{\Sc}{\mathcal{S}}
\newcommand{\OO}{\mathcal{O}}
\newcommand{\cC}{\mathcal{C}}
\newcommand{\cJ}{\mathcal{J}}
\newcommand{\cK}{\mathcal{K}}
\newcommand{\cL}{\mathcal{L}}
\newcommand{\cV}{\mathcal{V}}
\newcommand{\sm}{\mathrm{sm}}

\DeclareMathOperator{\Pic}{Pic}

\DeclareMathOperator{\Sym}{Sym}
\DeclareMathOperator{\mult}{mult}
\DeclareMathOperator{\rank}{rank}

\DeclareMathOperator{\diag}{diag}

\DeclareMathOperator{\res}{res}

\DeclareMathOperator{\Def}{Def}

\begin{document}

\title[Smooth and singular Scorza quartics]{Smooth and singular Scorza quartics}
\date{}
\author[M. G. Cottone]{Marco G.\ Cottone}
\address{Dipartimento di Matematica e Fisica, Universit\`a Roma Tre, Largo San Leonardo Murialdo 1,
00146 Roma, Italy}
\email{marcocottone14@gmail.com}

\author[F. Russo]{Francesco Russo}
\address{Dipartimento di Matematica e Informatica, Universit\`a degli Studi di Catania,
Viale A. Doria 5, 95125 Catania, Italy}
\email{francesco.russo@unict.it}
\thanks{FR is a member of the G.N.S.A.G.A. of INdAM\@.}

\subjclass[2020]{Primary 14H42, 14H10; Secondary 14K25, 14J70}
\keywords{Spin curves, theta characteristics, Scorza quartics, theta functions,
degenerations of curves}

\begin{abstract}
We prove that the Scorza quartic of a general even spin curve of
genus $g\ge3$ is smooth. In every such genus there also exist singular
Scorza quartics satisfying the transversality conditions of Dolgachev
and Kanev.

We define the theta quartic of an ineffective spin curve using the
fourth-order term of the logarithm of its theta function. It varies
algebraically and satisfies Scorza's polar equations pointwise. At a limit
of compact type with ineffective component theta characteristics,
it is the sum of the component theta quartics. For $g\ge3$ the Fermat quartic is a limit of smooth Scorza
quartics, yet no smooth ineffective spin curve has a theta quartic
projectively equivalent to it.

On the stack of ineffective spin curves the discriminant divisor has
class $4\cdot3^{g-1}\lambda$. We prove that the middle catalecticant is
invertible at every hyperelliptic point and give explicit singular
Scorza quartics in genera three and four.
\end{abstract}

\maketitle

\section*{Introduction}\label{sec:intro}

Gaetano Scorza introduced his construction for plane quartics
in~\cite{Sc1899} and extended it to arbitrary genus in~\cite{Sc1900}.
To a curve with an ineffective theta characteristic he associated
a quartic hypersurface in the canonical space, now called the
\emph{Scorza quartic}. The correspondence underlying this construction
was studied in~\cite{Sc1899a,Sc1907}.

Dolgachev and Kanev~\cite{DK} reformulated Scorza's construction in
terms of second polars and proved uniqueness up to scale under three
transversality conditions. Takagi and Zucconi~\cite{TZspin} verified
these conditions for a general even spin curve. Their construction of
trigonal spin curves via the quintic del Pezzo threefold extends earlier
work of Mukai~\cite{Mu1} to arbitrary genus (see~\cite{Zuc18}).
Farkas and Izadi~\cite{FI} gave a construction via Wirtinger duality.
If $\theta_\eta=\theta_0+\theta_2+\theta_4+\cdots$ is the Taylor
expansion at the origin of the theta function with characteristic
$\eta$, they identify the Scorza quartic $F(C,\eta)$ of a general even
spin curve of genus $g\ge3$, up to a nonzero scalar, with
$\tfrac12\theta_2^2-\theta_0\theta_4$~\cite[Theorem~0.6]{FI}.

Dolgachev and Kanev asked \emph{What are these mysterious quartic
hypersurfaces of Scorza?}~\cite[p.~218]{DK}. One basic question,
raised explicitly by Farkas and Izadi~\cite[p.~5]{FI}, is whether the
Scorza quartic of a general even spin curve is smooth. In genus three
this follows from the birationality of the Scorza
map~\cite[Theorem~7.8]{DK}. Our first result answers the question
in every genus $g\ge3$.

\begin{introthm}[Generic smoothness, Theorem~\ref{thm:main}]\label{introthm:main}
Let $g\ge3$. There is a dense Zariski open subset $W_g$ of the moduli space
$\Sc_g^+$ of smooth complex even spin curves such that, for every
$(C,\eta)\in W_g$, one has $h^0(C,\eta)=0$ and the Scorza quartic
$V(F(C,\eta))\subset\PP(H^0(C,\omega_C)^\vee)$ is smooth.
\end{introthm}

The proof of Theorem~A, given in Section~\ref{sec:degen}, rests on a distinction that we keep
throughout the paper. Let $(A,\Theta)$ be a principally polarized abelian
variety and let $\theta_\eta$ be a theta function with even characteristic
whose theta-null $\theta_\eta(0)$ is nonzero. We call the negative of the degree-four term in the logarithm of the normalized theta function
the \emph{theta quartic}. It is the intrinsic quartic form on $T_0A$ given by
\[
  Q_\eta=-\Bigl[\log\frac{\theta_\eta}{\theta_\eta(0)}\Bigr]_4
        =\frac{\tfrac12\theta_2^2-\theta_0\theta_4}{\theta_0^2}.
\]
For a Jacobian, $Q_\eta$ is defined whenever $\eta$ is ineffective and
varies holomorphically with the period matrix. We define the Scorza
quartic by the requirement that the space of solutions of Scorza's
polar equations be one-dimensional. In Section~\ref{sec:back} we
prove that $Q_\eta$ satisfies these equations at \emph{every} pair of
the Scorza correspondence of any nonhyperelliptic ineffective spin
curve (Proposition~\ref{prop:polar-property}). Thus whenever the
solution is unique up to scale, $Q_\eta$ represents the Scorza
quartic. Our proof gives a pointwise version of the argument
of~\cite[\S6]{FI} using Fay's identity and the Riemann--Kempf
singularity theorem. We also show that the theta quartics form an
algebraic family over the ineffective locus
(Proposition~\ref{prop:algebraic}).

On an arbitrary principally polarized abelian variety the condition
$\theta_0\ne0$ does not guarantee $Q_\eta\ne0$. In the notation of~\cite[(1)]{Gru},
$S_\tau=24\,\theta_0^2 Q_\eta$ for the chosen characteristic. Grushevsky~\cite[Theorem~4]{Gru} proves that this form
vanishes identically on the Coxeter--Todd abelian sixfold, although no
even theta constant vanishes there. For Jacobians, $Q_\eta$ is nonzero
for every ineffective theta characteristic, by the pointwise polar
identity, including its hyperelliptic version
(Remark~\ref{rem:1.3}), and by Lemma~\ref{lem:elliptic} in genus one.

By Proposition~\ref{prop:algebraic}, nonsingularity of the theta quartic is a Zariski open condition. Thus
it suffices to produce, in each genus, one smooth spin curve with nonsingular
theta quartic. We find such curves by degeneration, combining two simple
observations. First, the theta function of a curve of compact type with two components
is the product of the theta functions of its components. Hence, along a smoothing, the
theta quartics converge to the sum $Q_1(z)+Q_2(w)$ of the theta quartics of the
components, which is nonsingular exactly when both summands are
(Proposition~\ref{prop:gluing}). Second, the theta quartic of an elliptic curve
$E=\C/\pi(\Z+\tau\Z)$ with a nonzero two-torsion point never vanishes. In the
flat coordinate $v$ it equals
\[
  \tfrac1{24}\,\wp''(\omega)\,v^4=\tfrac1{12}\,(e-e')(e-e'')\,v^4 ,
\]
where $\omega$ is the corresponding half period, $e=\wp(\omega)$ and $e',e''$
are the other two roots of $4x^3-g_2x-g_3$ (Lemma~\ref{lem:elliptic}).
Attaching elliptic tails one at a time, starting from genus one, we obtain
nonsingular theta quartics in every genus. The calculation uses only
the value of the period matrix on the central fibre. We identify the
theta quartic with the Scorza quartic at the last step, on a dense
open subset of the spin moduli space.

Degenerating to a chain of $g$ elliptic curves gives a further
consequence (Corollary~\ref{cor:fermat}). For every $g\ge3$, the
Fermat quartic
\[
 z_1^4+\cdots+z_g^4=0
\]
is a limit of smooth Scorza quartics of smooth spin curves of genus $g$. Yet no smooth curve of genus $g$ with an ineffective theta characteristic has a theta quartic projectively equivalent to it. The obstruction comes from the ranks of the second polars along the Scorza correspondence.

Farkas and Izadi study the Szeg\H{o}--Hodge class along the boundary
and the limiting quartic at a general vanishing
theta-null~\cite[\S\S5 and~6.1]{FI}. In our degeneration the central
fibre is of compact type and both component theta-nulls are nonzero.
Degenerations to trees of elliptic curves will be studied further
in~\cite{Cottone}.

We next ask whether a Scorza quartic can be singular even when the spin curve satisfies all three transversality conditions of Dolgachev and Kanev. Let $\mathcal N_g$ be the stack of smooth ineffective spin curves, $N_g$ its coarse moduli space and $\lambda$ the first Chern class of the Hodge bundle. Write $\mathcal D_g$ for the zero scheme of the discriminant of $Q_\eta$ on $\mathcal N_g$ and $D_g$ for its reduced image in $N_g$.

\begin{introsecond}[Singular quartics, Proposition~\ref{prop:disc} and Theorem~\ref{thm:singular}]\label{thm:singularref}
For every $g\ge3$, $\mathcal D_g$ is a nonempty effective Cartier divisor of class $4\cdot3^{g-1}\lambda$, counted with vanishing multiplicities. The locus $D_g$ meets the hyperelliptic locus. The general point of each irreducible component of $D_g$ meeting that locus represents a nonhyperelliptic spin curve satisfying the transversality conditions of Dolgachev and Kanev and having a singular Scorza quartic.
\end{introsecond}

The key observation is that the middle catalecticant of $Q_\eta$ is invertible for every hyperelliptic curve with an ineffective theta characteristic (Proposition~\ref{prop:hypcat}). On the curve $y^2=x^{2g+2}-1$ we choose such a characteristic so that the singular locus of $Q_\eta$ contains two disjoint linear spaces of dimension $\lfloor(g+1)/3\rfloor-1$. Invertibility of the catalecticant persists under deformation and allows us to recover the transversality conditions away from the hyperelliptic locus.

Section~\ref{sec:singular} concludes with two explicit examples.
Our nodal plane quartic in genus three is the Scorza quartic of a
spin curve satisfying all three transversality conditions. In genus
four a union of two smooth quadrics is uniquely determined by the
polar conditions even though its middle catalecticant has a
one-dimensional kernel.

In the companion paper~\cite{Cottone_Russo} we address Dolgachev's
question on explicit constructions~\cite[\S3.8.1]{Zuc18}.
For a nonhyperelliptic ineffective spin curve of genus $g\ge3$
with reduced Scorza correspondence, $g$ general fibres determine
the quartic and fewer never suffice~\cite[Theorem~1.3]{Cottone_Russo}. The pointwise polar
identity of Proposition~\ref{prop:polar-property} makes it possible
to certify the reconstruction for individual curves. Contact curves
and secants of rational space quartics give smooth examples over
$\mathbb Q$ in genera four through seven, yielding new proofs of
Theorem~A in these genera without degeneration. The contact
construction also proves that $\Sc_4^+$ is unirational over
$\mathbb Q$. In genus four both constructions give Scorza K3
surfaces of geometric Picard number one. The same holds for a very
general even spin curve of genus four, whereas Bring's curve with its
invariant theta characteristic gives a surface of Picard number $19$. Finally, the cyclic
triple cover in Example~\ref{ex:genus4} is a special case of a
construction yielding singular Scorza quartics in every even genus
$g\ge4$~\cite[Theorem~5.1]{Cottone_Russo}.

\medskip

\noindent\textbf{Acknowledgements.}
MGC is grateful to the Scuola Superiore di Catania for its support throughout his studies.
FR is grateful to G.~Ottaviani, E.~Sernesi
and F.~Zucconi for the wonderful lectures on Scorza's contributions to this
fascinating topic at the meeting~\cite{Catania2016}, which deeply influenced his
perspective on the subject and were the starting point of this long-term
project. FR was partially supported by the EU -- NextGenerationEU under the MUR
PRIN 2022 program (Grant No.~20223B5S8L, project title: \emph{Birational
geometry of moduli spaces and special varieties}, CUP E53D23005410006).
We thank Anthropic and OpenAI for the (limited but) free usage program for
scientists.

\section{Scorza quartics and theta quartics}\label{sec:back}

\subsection{The Scorza correspondence}
A theta characteristic on a smooth curve $C$ of genus $g\ge1$ is a line bundle
$\eta$ with $\eta^{\otimes2}\simeq\omega_C$. Its parity is that of
$h^0(C,\eta)$ and $\eta$ is ineffective if $h^0(C,\eta)=0$. Ineffective theta
characteristics are even and parity is invariant under deformation~\cite{Mumford71}.
For $g\ge2$ let $\Sc_g^+$ denote the irreducible moduli space of smooth even spin curves
constructed by Cornalba in~\cite{Co}.
For $g=1$ we work with elliptic curves with a chosen origin and a nonzero point of order two
and write $\Sc_1^+=Y_1(2)$ for their irreducible coarse moduli space.
In every genus, $N_g\subset\Sc_g^+$ denotes the open locus of ineffective pairs $(C,\eta)$.
Even theta characteristics on an elliptic curve are the nontrivial two-torsion line bundles. They have no sections,
so that $N_1=\Sc_1^+$. Put
$V_C=H^0(C,\omega_C)^\vee=T_0JC$, where $JC=\Pic^0(C)$. Thus $\PP(V_C)$ is the
canonical space and $\Sym^4V_C^\vee=\Sym^4H^0(C,\omega_C)$.

Let $\eta$ be ineffective. By Riemann--Roch, $h^0(C,\eta(x))=1$ for every
$x\in C$. The \emph{Scorza correspondence} of $(C,\eta)$ is
\[
  I_\eta=\{(x,y)\in C\times C:\ h^0(C,\eta(x-y))>0\}.
\]

Let \(\delta:C\times C\to JC\) be the difference map, \((x,y)\mapsto\mathcal O_C(x-y)\). We give \(I_\eta\) the divisor structure \(\delta^*\Theta_\eta\), where
\begin{equation}\label{eq:Thetaeta}
\Theta_\eta=\{\xi\in JC:\ h^0(C,\eta\otimes\xi)>0\}
\end{equation}
is the theta divisor. The scheme-theoretic fibre over $x$ of the first
projection is the unique effective divisor $D_x\in|\eta(x)|$
(see~\cite[\S7.1]{DK}). The correspondence is symmetric by Serre
duality and disjoint from the diagonal by ineffectivity. Both projections
are finite flat of degree $g$, since the fibres have constant length $g$
over the smooth curve $C$. For $(x,y)\in I_\eta$ we have
$h^0(C,\eta(x-y))=1$ since
$H^0(C,\eta(x-y))\subseteq H^0(C,\eta(x))$. By Serre duality and Riemann--Roch,
$h^0(C,\eta(y-x))=1$ as well. Let $\widetilde D_{x,y}$ be the unique effective
divisor in $|\eta(x-y)|$. The product of generators of $H^0(C,\eta(x-y))$ and
$H^0(C,\eta(y-x))$ is a canonical form $h_{x,y}$, well defined up to a nonzero
scalar, and with divisor
\[
  D_{x,y}=\widetilde D_{x,y}+\widetilde D_{y,x}.
\]

Assume now that $g \geq 3$ and that $C$ is not hyperelliptic so that the canonical map
$\varphi_C\colon C\to\PP(V_C)$ is an embedding. For $x\in C$ and a local
coordinate $t$ at $x$, the linear form $\omega(x)\colon\alpha\mapsto(\alpha/dt)(x)$
on $H^0(C,\omega_C)$ is a nonzero vector of $V_C$ representing the point
$\varphi_C(x)$. For a quartic $F\in\Sym^4V_C^\vee$ and $x,y\in C$ we write
\[
  P_{x,y}F=\partial_{\omega(x)}\partial_{\omega(y)}F\in\Sym^2V_C^\vee
\]
for the \emph{second polar} of $F$ with respect to $\varphi_C(x)$ and
$\varphi_C(y)$. It is well defined up to a nonzero scalar and, up to the factor
$12$, it is the quadric obtained by inserting $\omega(x)$ and $\omega(y)$ into
two arguments of the symmetric four-linear form of $F$ (see~\cite[(7)
and~(8)]{FI}).

\subsection{Scorza quartics}
Write $\Gamma(\eta)\subset\PP(V_C^\vee)$ for the reduced image of the
face map $(x,y)\mapsto[h_{x,y}]$ on $I_\eta$. This is the restriction
of the Gauss map of $\Theta_\eta$ along $\delta$, since
$h^0(C,\eta(x-y))=1$ (see the proof of
Proposition~\ref{prop:polar-property}). We use the three conditions
of Dolgachev and Kanev~\cite[\S9.1]{DK} in the following form.
\begin{enumerate}[label=\textnormal{(A\arabic*)},leftmargin=*]
\item A general face has precisely two preimages, $(x,y)$ and $(y,x)$.
\item No quadric in $\PP(V_C^\vee)$ contains $\Gamma(\eta)$.
\item The correspondence $I_\eta$ is reduced.
\end{enumerate}
In~\cite[\S1.2]{TZspin} the stronger condition that $I_\eta$ be smooth
is used in place of (A3). Under (A1)--(A3) the polarity isomorphism
of Dolgachev and Kanev determines a quartic
$F\in\Sym^4H^0(C,\omega_C)$ up to scale. Its second polars satisfy
Scorza's condition~\cite{Sc1900}
\begin{equation*}
  P_{x,y}F\in\C\cdot h_{x,y}^2\qquad\text{for all }(x,y)\in I_\eta.
  \tag{S}\label{eq:S}
\end{equation*}
Whenever the solution space of~\eqref{eq:S} is one-dimensional, we
denote a generator by $F(C,\eta)$ and call it the \emph{Scorza quartic}
of $(C,\eta)$. We use the same name for its zero locus.
For $g\ge3$ we fix a dense Zariski open subset $U_g\subset N_g$ on
which $C$ is nonhyperelliptic and (A1)--(A3) hold. Such an open
subset exists by~\cite{TZspin} (see also~\cite{FI}).

\subsection{Theta quartics}\label{sec:thetaquart}
Let $(A,\Theta)$ be a principally polarized abelian variety of dimension
$g\ge1$ and let $V=T_0A$. Fix a symplectic basis of $H_1(A,\Z)$, with period
matrix $\tau$ and corresponding flat coordinates $z$ on $V$, and an even
characteristic $\eta\in(\tfrac12\Z/\Z)^{2g}$. Let
$\theta_\eta(z)=\theta[\eta](z,\tau)$ be the symmetric theta function with characteristic
$\eta$. It is an even function and its zero divisor $\Theta_\eta$ is a
symmetric translate of $\Theta$. Write
\[
  \theta_\eta=\theta_0+\theta_2+\theta_4+\cdots
\]
for its expansion at the origin into homogeneous polynomials $\theta_{2k}$ of
degree $2k$.

\begin{definition}\label{def:thetaquartic}
Suppose $\theta_0\ne0$ and put $F_\theta=\tfrac12\theta_2^2-\theta_0\theta_4$.
The \emph{theta quartic} of $(A,\Theta_\eta)$ is
\begin{equation}\label{eq:normalized}
  Q_\eta=\frac{F_\theta}{\theta_0^2}=-\Bigl[\log\frac{\theta_\eta}{\theta_0}\Bigr]_4
  \in\Sym^4V^\vee ,
\end{equation}
where the brackets extract the homogeneous term of degree four.
\end{definition}

A change of symplectic basis, with the corresponding change of characteristic, multiplies $\theta_\eta$ by a factor $c\exp(q)$,
with $c$ a nonzero constant and $q$ a quadratic form, and acts linearly on the
coordinates~\cite{Igusa,BL}. Such a factor leaves $Q_\eta$ unchanged so $Q_\eta$
is an intrinsic element of $\Sym^4V^\vee$. It depends holomorphically on $\tau$
on the open subset of the Siegel space where $\theta[\eta](0,\tau)\ne0$.

If $C$ is a smooth curve with an even theta characteristic $\eta$, we apply this
to $A=JC$ and to the symmetric divisor $\Theta_\eta$ defined in \eqref{eq:Thetaeta},
whose theta function has the characteristic attached to $\eta$ by Riemann's
theorem. By Riemann's singularity theorem~\cite{Kempf},
\cite[Chapter~VI]{ACGH}, $\mult_\xi\Theta_\eta=h^0(C,\eta\otimes\xi)$. In
particular $\theta_0\ne0$ if and only if $h^0(C,\eta)=0$. Hence the theta
quartic $Q_\eta\in\Sym^4H^0(C,\omega_C)$ is defined for every
$(C,\eta)\in N_g$. Farkas and Izadi proved that, for $g\ge3$, the Scorza quartic
of a general even spin curve is proportional to
$Q_\eta$~\cite[Theorem~0.6]{FI}.
We recall the argument of Farkas and Izadi and give the details needed to prove that $Q_\eta$ satisfies Scorza's condition~\eqref{eq:S} for every smooth nonhyperelliptic curve of genus $g\ge3$ with an ineffective theta characteristic.

\begin{proposition}\label{prop:polar-property}
Let $C$ be a smooth nonhyperelliptic curve of genus $g\ge3$ with an ineffective
theta characteristic $\eta$. For every $(x,y)\in I_\eta$ the second polar
$P_{x,y}Q_\eta$ of the theta quartic is a nonzero multiple of $h_{x,y}^2$. In
particular $Q_\eta$ is a nonzero solution of~\eqref{eq:S}. Moreover $Q_\eta$ is
invariant under the automorphisms of $(C,\eta)$.
\end{proposition}

\begin{proof}
Let $J=JC$, let $\Lambda\subset V_C$ be the period lattice and let
$\theta=\theta_\eta$, an even function on $V_C$ with $\theta(0)\ne0$. For
$u,v\in V_C$ put
\[
  s_{uv}=\theta\,\partial_u\partial_v\theta-\partial_u\theta\,\partial_v\theta
  =\theta^2\,\partial_u\partial_v\log\theta .
\]
Under translation by $\Lambda$ the function $\log\theta$ changes by affine
linear functions, showing that $\partial_u\partial_v\log\theta$ is $\Lambda$-periodic and
that $s_{uv}$ is a section of $\OO_J(2\Theta_\eta)$. Its restriction to $\Theta_\eta$
is $-\partial_u\theta\,\partial_v\theta|_{\Theta_\eta}$. Multiplication by
$\theta$ gives an exact sequence
\[
  0\to\OO_J(\Theta_\eta)\to\OO_J(2\Theta_\eta)\to\OO_{\Theta_\eta}(2\Theta_\eta)\to0
\]
and $H^1(J,\OO_J(\Theta_\eta))=0$ (see e.g.~\cite{BL}). Hence restriction to
$\Theta_\eta$ is surjective on global sections and its kernel is spanned by
$\theta^2$, which does not vanish at the origin. Therefore
\[
  \sigma_{uv}=s_{uv}-\frac{s_{uv}(0)}{\theta(0)^2}\,\theta^2
\]
is the unique section of $\OO_J(2\Theta_\eta)$ vanishing at the origin whose
restriction to $\Theta_\eta$ is $-\partial_u\theta\,\partial_v\theta|_{\Theta_\eta}$.

Near the origin,
\[
  \frac{\sigma_{uv}}{\theta^2}
  =\partial_u\partial_v\log\theta-(\partial_u\partial_v\log\theta)(0).
\]
This even function has zero constant term. Its quadratic term is $-\partial_u\partial_v Q_\eta$
so multiplication by $\theta^2$ gives
\begin{equation}\label{eq:jet}
  [\sigma_{uv}]_2=\theta_0\,\partial_u\partial_v\theta_4
  -\theta_2\,\partial_u\partial_v\theta_2-\partial_u\theta_2\,\partial_v\theta_2
  =-\partial_u\partial_vF_\theta .
\end{equation}

Now let $(x,y)\in I_\eta$, choose local coordinates $t_x$ at $x$ and $t_y$ at $y$ and put
$u=\omega(x)$ and $v=\omega(y)$. Let $a\in V_C$ be a lift of the class of
$\OO_C(x-y)$ under the Abel--Jacobi isomorphism $V_C/\Lambda\simeq J$. Then
$\theta(a)=\theta(-a)=0$, and $\theta(z+a)\theta(z-a)$ is again a section of
$\OO_J(2\Theta_\eta)$ by the Theorem of the Square~\cite{BL}. We claim that there are constants
 $c_1$ and $c_2$, depending
on $x$, $y$ and the local coordinates, such that
\begin{equation}\label{eq:fay}
  \theta(z+a)\,\theta(z-a)=c_1\,s_{uv}(z)+c_2\,\theta(z)^2 .
\end{equation}
Choose the Abel integral from $y$ to $x$ representing $a$. For the Riemann theta function
$\theta_{\mathrm R}$, after clearing denominators, the twice-degenerate Fay identity~\cite[formula (39) of Corollary 2.12]{Fay} gives that
\[
  \theta_{\mathrm R}(z+a)\,\theta_{\mathrm R}(z-a)
  =E(x,y)^2\bigl(\theta_{\mathrm R}\,\partial_u\partial_v\theta_{\mathrm R}
  -\partial_u\theta_{\mathrm R}\,\partial_v\theta_{\mathrm R}
  +B(x,y)\,\theta_{\mathrm R}^2\bigr)(z)
\]
for every $z\in V_C$. Here $E(x,y)$ is the prime form~\cite[Definition~2.1]{Fay} and $B(x,y)=d_xd_y\log E(x,y)$ is the canonical bidifferential, denoted $\omega(x,y)$ in~\cite[Corollary~2.6]{Fay}, both read as scalars in the trivializations given by $t_x$ and $t_y$. Write $\theta=c\,e^{\lambda}\,\theta_{\mathrm R}(\,\cdot\,+\delta)$ with $c\in\C^*$,
$\lambda$ linear and $\delta$ a half-period. Applying the identity at $z+\delta$ and multiplying by
$c^2e^{2\lambda(z)}$ gives~\eqref{eq:fay} because $\lambda(z+a)+\lambda(z-a)=2\lambda(z)$ and
$\partial_u\partial_v\lambda=0$, yielding
\[
  c_1=E(x,y)^2,\qquad c_2=E(x,y)^2\,B(x,y).
\]
In particular $c_1\neq0$, because the prime form vanishes only on the diagonal~\cite[p.~16]{Fay}.
Evaluating~\eqref{eq:fay} at $z=0$ gives $c_2=-c_1s_{uv}(0)/\theta(0)^2$ so that the
right-hand side of~\eqref{eq:fay} equals $c_1\sigma_{uv}$. Since $c_2/c_1=B(x,y)$, this says $B(x,y)=-\partial_u\partial_v\log\theta(0)$, which is formula~(29) in~\cite[Corollary~2.6]{Fay} with $e=\delta$. Let
$\ell_{\pm a}=d\theta(\pm a)$ be the linear terms at $z=0$ of $\theta(z\pm a)$.
Since $d\theta$ is odd, $\ell_{-a}=-\ell_a$, and the quadratic term of the
left-hand side of~\eqref{eq:fay} is $\ell_a\ell_{-a}=-\ell_a^2$. Comparing
quadratic terms by means of~\eqref{eq:jet} we obtain
\[
  c_1\,\partial_u\partial_vF_\theta=\ell_a^2 .
\]
Set $L=\eta(x-y)$. Since $h^0(C,L)=1$, Riemann's singularity theorem gives $\ell_a\ne0$.
By the Riemann--Kempf theorem~\cite{Kempf}, the conormal line to $\Theta_\eta$ at $a$ is the image of
\[
 H^0(C,L)\otimes H^0(C,\omega_C\otimes L^{-1})\longrightarrow H^0(C,\omega_C).
\]
Here $\omega_C\otimes L^{-1}=\eta(y-x)$, yielding that the image is spanned by $h_{x,y}$.
It follows that $P_{x,y}F_\theta$ is a nonzero multiple of $h_{x,y}^2$ and hence so is $P_{x,y}Q_\eta =\theta_0^{-2}P_{x,y}F_\theta$.

Finally, an automorphism of $(C,\eta)$ acts on $V_C$ by a linear map
$\phi$ preserving $\Lambda$ and $\Theta_\eta$. The quotient
$(\theta_\eta\circ\phi)/\theta_\eta$ is an entire function without
zeros on $V_C$. Its logarithm has affine linear quasi-periods, so
its second derivatives are periodic holomorphic functions and hence
constant on the compact torus $J$. The logarithm has degree at most
two. Taking fourth-order terms in~\eqref{eq:normalized} gives
$Q_\eta\circ\phi=Q_\eta$.
\end{proof}

\begin{remark}\label{rem:1.3}
The conclusion of Proposition~\ref{prop:polar-property}, namely that $P_{x,y}Q_\eta$ is a nonzero
multiple of $h_{x,y}^2$ for every $(x,y)\in I_\eta$, also holds for a hyperelliptic curve of genus
$g\ge2$ with an ineffective theta characteristic, if $P_{x,y}$ is defined using the evaluation vectors
$\omega(x)$ and $\omega(y)$. The proof only uses that $x$ and $y$ are distinct points of $C$, so it
applies even when their canonical images coincide.
\end{remark}

We give the uniqueness argument, following~\cite{FI}, since a
variant of it will also apply to special spin curves in
Section~\ref{sec:singular}.

\begin{corollary}\label{cor:identification}
Let $(C,\eta)\in N_g$ with $C$ nonhyperelliptic of genus $g\ge3$.
If the solution space of~\eqref{eq:S} is one-dimensional, it is
spanned by $Q_\eta$. In
particular $F(C,\eta)$ is proportional to $Q_\eta$ for every $(C,\eta)\in U_g$,
in agreement with~\cite[Theorem~0.6]{FI}.
\end{corollary}

\begin{proof}
By Proposition~\ref{prop:polar-property}, $Q=Q_\eta$ is a nonzero solution of~\eqref{eq:S},
which proves the first assertion. We verify uniqueness on $U_g$ for the condition
as written, which allows a second polar to vanish.
For a quartic $G$ let $T_G\colon\Sym^2 V_C\to\Sym^2 V_C^\vee$ be its second polar map.
For $i=(x,y)\in I_\eta$, put $w_i=\omega(x)\omega(y)$ and $h_i=h_{x,y}$.
On $U_g$ the Scorza correspondence is reduced by hypothesis (A3) of~\cite[\S 9.1]{DK}. Its first projection is finite and generically \'etale in characteristic zero.
For general $x\in C$ its fibre is therefore the reduced divisor $D_x=y_1+\cdots+y_g$
cut out by the unique section of $\eta(x)$. Since $\OO_C(D_x)\simeq\eta(x)$, we have
\[
 H^0(C,\omega_C(-D_x))\simeq H^0(C,\eta(-x))=0 .
\]
Thus evaluation at $y_1,\ldots,y_g$ is injective on $H^0(C,\omega_C)$.
Both source and target have dimension $g$ so that the vectors $\omega(y_1),\ldots,\omega(y_g)$
form a basis of $V_C$ after choosing local parameters. Reducedness is used here to identify
restriction to $D_x$ with evaluation at its distinct points.
Consequently the products $\omega(x)\omega(y_k)$ span $\omega(x)V_C$.
As $x$ varies over a dense open subset of $C$, the vectors $\omega(x)$ span $V_C$
by nondegeneracy of the canonical curve. Hence the $w_i$ span $\Sym^2 V_C$.

By Proposition~\ref{prop:polar-property}, $T_Q(w_i)$ is a nonzero multiple of $h_i^2$ for every $i$.
For any solution $G$ we may therefore write $T_G(w_i)=\lambda_i T_Q(w_i)$. Symmetry of the polarizations of $G$ and $Q$ gives
\[
  (\lambda_i-\lambda_j)\langle T_Q(w_i),w_j\rangle=0 .
\]
For fixed $i$, the pairing with $j=(s,t)$ vanishes precisely when $h_i$ vanishes at $s$ or at $t$.
Only finitely many $j$ have this property since both projections $I_\eta\to C$ have finite fibres.
Given two indices, choose a third outside both finite sets. The three scalars are equal.
Thus $T_G=\lambda T_Q$ and polarization gives $G=\lambda Q$, concluding the proof of the second part.
\end{proof}

Holomorphic dependence on the periods does not by itself imply
algebraicity on a nonproper base. To show that the discriminant
locus is Zariski closed, we construct $Q_\eta$ algebraically in
families. The construction is a relative version of the lift
$\sigma_{uv}$ and the jet calculation~\eqref{eq:jet} in the proof
of Proposition~\ref{prop:polar-property}.

\begin{proposition}\label{prop:algebraic} Let $g\ge1$, let $B$ be a smooth complex scheme of finite type and let $\pi\colon\cC\to B$ be a family of
smooth curves of genus $g$ with a relative theta characteristic, that is, a line bundle $\eta$ on $\cC$
whose restriction $\eta_b$ to every fibre $C_b$ is a theta characteristic. Assume $h^0(C_b,\eta_b)=0$ for
every $b\in B$ and let $\EE_B=\pi_*\omega_{\cC/B}$ be the Hodge bundle. Then there is an algebraic section
$Q$ of $\Sym^4\EE_B$ whose value at every $b\in B$ is the theta
quartic $Q_{\eta_b}$. The following properties hold.
\begin{enumerate}
\item[(a)] if $\Sigma\subset\Sym^4(\C^g)^\vee$ is a Zariski closed cone invariant under $GL_g(\C)$, the set of
$(C,\eta)\in N_g$ with $Q_\eta\in\Sigma$ is Zariski closed in $N_g$.
\item[(b)] $Q$ vanishes nowhere on $B$, so that
$b\mapsto[Q_{\eta_b}]$ is a morphism to the projective bundle of lines in $\Sym^4\EE_B$.
\end{enumerate}
\end{proposition}

\begin{proof}
We first construct a bilinear map by three algebraic operations on
the relative Jacobian. We differentiate the canonical section along
the theta divisor, lift products of the resulting sections to sections
vanishing at the origin and take their quadratic jets there. We then
identify the resulting quartic on each fibre by~\eqref{eq:jet}.

Let $p\colon\cJ\to B$ be the relative Jacobian $\Pic^0_{\cC/B}$,
an abelian scheme with zero section $e$, and put
$\cV=e^*T_{\cJ/B}\simeq\EE_B^\vee$. The relative theta divisor
$\Theta\subset\cJ$ has fibres
\[
  \Theta_b=\{\xi\in J C_b:h^0(C_b,\eta_b\otimes\xi)>0\}.
\]
We recall the determinantal construction to specify its scheme
structure (cf.~\cite[Chapter~VI]{ACGH}). After an \'etale base change
on $B$ we may choose a section of the smooth curve family and hence
a Poincar\'e bundle $\mathcal P$ on $\cC\times_B\cJ$. Let
$\mathrm{pr}_1,\mathrm{pr}_2$ be the projections and put
$\mathcal M=\mathrm{pr}_1^*\eta\otimes\mathcal P$.
Locally on $\cJ$ the perfect complex $R\mathrm{pr}_{2*}\mathcal M$
is represented in degrees zero and one by a map of vector bundles
of equal rank, since the fibrewise Euler characteristic is zero.
Its determinant generates the zeroth Fitting ideal of
$R^1\mathrm{pr}_{2*}\mathcal M$. This ideal is unchanged by twisting
$\mathcal P$ by the pullback of a line bundle from $\cJ$, so the local
equations define a global subscheme. On each Jacobian fibre the
determinant cuts out the usual reduced theta divisor~\cite{Kempf,ACGH}.
The fibrewise Cartier criterion gives a relative effective Cartier
divisor, flat over $B$ and disjoint from $e(B)$ by ineffectivity.
Each $\Theta_b$ is symmetric since $h^0(C_b,\eta_b\otimes\xi^{-1})=h^0(C_b,\eta_b\otimes\xi)$ by Serre duality
and Riemann--Roch. Let $\cL=\OO_\cJ(\Theta)$ with canonical section $s_\Theta$.

The divisor $\Theta$ is reduced, being flat over the reduced base
$B$ with reduced fibres. Thus $[-1]^*\Theta=\Theta$. The canonical
isomorphism $[-1]^*\cL\simeq\cL$ taking $[-1]^*s_\Theta$ to $s_\Theta$
acts trivially on $e^*\cL$, since $s_\Theta$ does not vanish there.
With the induced linearization on $\cL^2$, all its sections on each
fibre are even~\cite{BL}. Let $\cK$ be the kernel of evaluation
$p_*\cL^2\to e^*\cL^2$ and let $I_e$ be the
ideal of $e(B)$. Since $[-1]$ acts by $-1$ on $I_e/I_e^2\simeq\cV^\vee$ and trivially on $e^*\cL^2$, every
section of $\cK$ vanishes to order at least two along $e(B)$. Its class modulo $I_e^3$ gives an
$\OO_B$-linear map
\[
  j_2\colon\cK\to(I_e^2/I_e^3)\otimes e^*\cL^2\simeq\Sym^2\cV^\vee\otimes e^*\cL^2 ,
\]
which in flat coordinates sends a section to the quadratic term of its Taylor expansion at the origin.

 Indeed, the zero section of the smooth morphism $p$ is a regular immersion with conormal bundle $e^*\Omega^1_{\cJ/B}=\cV^\vee$. Multiplication therefore induces canonical isomorphisms
\[
  \Sym^k(I_e/I_e^2)\ \xrightarrow{\ \sim\ }\ I_e^k/I_e^{k+1}
  \qquad(k\geq 1)
\]
on $B$. For $k=2$ this explains why the quadratic term is intrinsic.
If a local representative vanishes to order at least two,
multiplication by a unit affects its class modulo $I_e^3$ only
through the restriction of the unit to $e(B)$.
This accounts for the factor $e^*\cL^2$ in the target of $j_2$.

 On every fibre, $h^i(\cL_b)=h^i(\cL_b^2)=0$ for $i>0$,
$h^0(\cL_b)=1$ and $h^0(\cL_b^2)=2^g$. From the exact sequence
on $\cJ$
\[
 0\to\cL\xrightarrow{\ s_\Theta\ }\cL^2\to\cL^2|_\Theta\to0
\]
and its restrictions to the fibres we obtain
$h^0(\Theta_b,\cL_b^2|_{\Theta_b})=2^g-1$ and vanishing of the higher
cohomology. By cohomology and base change~\cite[III.12.11]{Hartshorne},
$p_*\cL^2$ and $p_*(\cL^2|_\Theta)$ are locally free of ranks $2^g$ and
$2^g-1$ and commute with base change. Restriction is surjective with
kernel $\OO_B\,s_\Theta^2$. Since $e^*(s_\Theta^2)$ vanishes nowhere,
$p_*\cL^2=\OO_B\,s_\Theta^2\oplus\cK$ and restriction induces an isomorphism
$\res\colon\cK\to p_*(\cL^2|_\Theta)$.

 A local section $u$ of $\cV$ is a translation-invariant vertical vector field
on $\cJ$. Since $s_\Theta$ vanishes on $\Theta$, the contraction of $u$ with the differential of $s_\Theta$ along
$\Theta$ is a well-defined section $(\partial_us_\Theta)|_\Theta$ of $\cL|_\Theta$. This gives an
$\OO_B$-linear map
\[
  \mu\colon\Sym^2\cV\to p_*(\cL^2|_\Theta),\qquad
  u\cdot v\mapsto(\partial_us_\Theta)|_\Theta\,(\partial_vs_\Theta)|_\Theta .
\]

To see why no connection on $\cL$ is needed, write $s_\Theta=f\ell$ in a local frame $\ell$. The derivative along the divisor is represented by $u(f)\ell|_\Theta$. Replacing $\ell$ by $a\ell$, with $a$ a unit, gives
\[
  u(a^{-1}f)\,a\ell
  =u(f)\ell-a^{-1}u(a)f\ell .
\]
The last summand vanishes on the subscheme defined by $f$. Thus the local expressions agree
on all of $\Theta$, including its singular locus.

Put
\[
 \beta=j_2\circ\res^{-1}\circ\mu\colon
 \Sym^2\cV\longrightarrow\Sym^2\cV^\vee\otimes e^*\cL^2 .
\]
Since $e^*(s_\Theta^2)$ is nowhere zero, diagonal evaluation defines an algebraic section $Q$ of $\Sym^4\cV^\vee=\Sym^4\EE_B$ by
\[
  Q(z)=\frac{\beta(z\cdot z)(z)}{12\,e^*(s_\Theta^2)} .
\]
Here the final argument means evaluation of a quadratic form at $z$. It remains to identify this section on each fibre. Restriction and evaluation commute with passage to the fibres by the base change statements above and the splitting of the evaluation map. The same holds for $\mu$ and $j_2$ by their descriptions in terms of relative differentiation and the conormal bundle of the zero section.

Fix $b\in B$. Choose a symplectic basis and flat coordinates on the universal cover of $J_b$. In the classical theta trivialization, $s_{\Theta_b}$ is represented by $c\theta$, where $\theta=\theta_{\eta_b}$ and $c\in\C^*$, since the two sections have the same divisor. For $u,v\in\cV_b$, the section $-c^2\sigma_{uv}$ vanishes at the origin and restricts to $c^2\partial_u\theta\,\partial_v\theta$ on $\Theta_b$. Uniqueness of the lift and~\eqref{eq:jet} give
\[
 \beta_b(u\cdot v)=-c^2[\sigma_{uv}]_2
                  =c^2\partial_u\partial_v F_\theta .
\]
The jet computation uses only evenness and $\theta_0\ne0$, so it applies in every genus considered here. In the same trivialization we have $e^*(s_\Theta^2)(b)=c^2\theta_0^2$. Since the second derivative of $F_\theta((1+t)z)$ at $t=0$ is $12F_\theta(z)$, we obtain
\[
 Q(b)(z)=\frac{c^2(\partial_z\partial_z F_\theta)(z)}
                  {12c^2\theta_0^2}
         =\frac{F_\theta(z)}{\theta_0^2}=Q_{\eta_b}(z).
\]

For~(a) we work on an \'etale atlas of the spin stack, using the pointed elliptic moduli problem
in genus one. In a local frame of $\EE_B$ the locus in question is the inverse image of $\Sigma$ under an
algebraic section. It is closed and independent of the frame by $GL_g(\C)$-invariance. It descends to a
closed locus on the coarse moduli space since \'etale locally the coarse moduli map is a quotient by a
finite group~\cite[\S\S4--5]{Co}. For~(b), $Q(b)=Q_{\eta_b}\ne0$ for every $b\in B$, by
Proposition~\ref{prop:polar-property} and Remark~\ref{rem:1.3} if $g\ge2$ and by Lemma~\ref{lem:elliptic} if $g=1$. Hence the map
$b\mapsto[Q(b)]=[Q_{\eta_b}]$ is a morphism to the projective bundle of lines in $\Sym^4\EE_B$.
Here reducedness of the base suffices both for the equality
$[-1]^*\Theta=\Theta$ and for the uniqueness of $Q$ given its
fibrewise values. In our applications we can take the smooth bases
of \'etale charts of the spin stack.
\end{proof}

\section{Smoothness of general Scorza quartics}\label{sec:degen}

We call a (homogeneous) quartic form $Q$ on a complex vector space $V$ \emph{nonsingular} if
$dQ(v)=0$ implies $v=0$. For $\dim V\ge2$, Euler's identity makes this equivalent to $V(Q)\subset\PP(V)$ being a smooth
hypersurface of degree four. For $\dim V=1$, the condition is simply $Q\ne0$. For $g\ge1$ let $N_g^{\sm}\subset N_g$ be the set of ineffective
spin curves whose theta quartic is nonsingular. Singular quartic forms, the
zero form included, constitute a $GL_g(\C)$-invariant Zariski closed cone in
$\Sym^4(\C^g)^\vee$ so that $N_g^{\sm}$ is Zariski open in $N_g$ by
Proposition~\ref{prop:algebraic}. By Corollary~\ref{cor:identification}, the
Scorza quartic is smooth on $N_g^{\sm}\cap U_g$ for $g\ge3$.
By irreducibility of $\Sc_g^+$, it remains to show that $N_g^{\sm}$
is nonempty. We do this by finding a one-parameter smoothing for
which the quartics vary holomorphically and have a nonsingular limit.
This requires no algebraic extension of $Q$ across the boundary
of the spin moduli space.

\subsection{Elliptic curves}

Let $E=\C/\Lambda$ with $\Lambda=\pi(\Z+\tau\Z)$ and $\operatorname{Im}\tau>0$,
and let $v$ be the coordinate of $\C$. It differs from the normalized
coordinate by the factor $\pi$. We write $\wp$ and $\sigma$ for the Weierstrass
functions of $\Lambda$, $e_1,e_2,e_3$ for the values of $\wp$ at the half
periods $\omega_1=\pi/2$, $\omega_2=\pi/2+\pi\tau/2$, $\omega_3=\pi\tau/2$, and
$\vartheta_k(v)=\vartheta_k(v\,|\,\tau)$, $k=2,3,4$, for Jacobi's even theta
functions, so that $\vartheta_2,\vartheta_3,\vartheta_4$ vanish at
$\omega_1,\omega_2,\omega_3$, respectively.

\begin{lemma}\label{lem:elliptic}
Let $\eta$ be an even theta characteristic on $E$ and let $\omega\in\tfrac12\Lambda\setminus\Lambda$ be the corresponding
half period, whose class is a nonzero point of $JE[2]$. Then $h^0(E,\eta)=0$ and the theta quartic of $(E,\eta)$ is
\[
  Q_\eta(v)=\tfrac{1}{24}\,\wp''(\omega)\,v^4=\tfrac1{12}\,(e-e')(e-e'')\,v^4\neq0 ,
\]
where $e=\wp(\omega)$ and $e',e''$ are the other two roots of
$4x^3-g_2x-g_3$. In terms of the theta-nulls $\vartheta_k=\vartheta_k(0)$, the
theta quartics of $\vartheta_2$, $\vartheta_3$ and $\vartheta_4$ are,
respectively,
\[
  \tfrac1{12}\,\vartheta_3^4\vartheta_4^4\,v^4,\qquad
  -\tfrac1{12}\,\vartheta_2^4\vartheta_4^4\,v^4,\qquad
  \tfrac1{12}\,\vartheta_2^4\vartheta_3^4\,v^4.
\]
\end{lemma}

\begin{proof}
Since $\eta\not\simeq\OO_E$ has degree zero, $h^0(E,\eta)=0$. The theta function
$\theta_\eta$ vanishes simply exactly on $\omega+\Lambda$, and so does
$\sigma(v+\omega)$. Their quotient is an entire function without zeros whose
logarithm has affine linear quasi-periods, hence it is the exponential of a
polynomial of degree at most two. Such a factor does not change the quartic
term in~\eqref{eq:normalized}, yielding $Q_\eta=-[\log\sigma(v+\omega)]_4$. Now
$(\log\sigma)''=-\wp$, and the Taylor expansion of $\wp$ at $\omega$ is
$e+\tfrac12\wp''(\omega)v^2+O(v^4)$, because $\wp'(\omega)=0$ and $\wp$ is even
about $\omega$. Integrating twice gives
$[\log\sigma(v+\omega)]_4=-\wp''(\omega)v^4/24$. Put $f(X)=4(X-e)(X-e')(X-e'')$. Differentiation of $\wp'^2=f(\wp)$ gives
$2\wp''=f'(\wp)$ wherever $\wp'\ne0$. By continuation this holds at $\omega$ as well, so
$\wp''(\omega)=f'(e)/2=2(e-e')(e-e'')\ne0$. With $2\omega_1=\pi$, the identities
$e_1-e_2=\vartheta_4^4$, $e_1-e_3=\vartheta_3^4$ and $e_2-e_3=\vartheta_2^4$
give the three stated coefficients~\cite[\S23.6]{DLMF}.
\end{proof}

The next result shows that theta quartics add when two curves are glued at a point.

\begin{proposition}[Two-component gluing]\label{prop:gluing}
For $i=1,2$ let $(D_i,\eta_i)$ be a smooth curve of genus $g_i\ge1$ with an
ineffective theta characteristic and let $Q_i=Q_{\eta_i}$ be its theta quartic.
Put $g=g_1+g_2$, identify points $p_1\in D_1$ and $p_2\in D_2$ to obtain a curve
$C_0$ of compact type and let $P$ be the limiting spin structure on $C_0$
determined by $\eta_1$ and $\eta_2$. Then $P$ is even, its spin bundle has no
nonzero sections and $P$ admits spin smoothings $(C_t,\eta_t)_{t\in\Delta}$
over a disc with $C_t$ smooth for $t\ne0$. If $g\ge3$, they can be chosen with
$(C_t,\eta_t)\in U_g$ for $t\ne0$. For every such smoothing, after shrinking
$\Delta$, the following statements hold.
\medskip
\begin{enumerate}[label=(\alph*) ]
\item $h^0(C_t,\eta_t)=0$ for $t\ne0$ and, under the trivialization of the
Hodge bundle by normalized differentials, the theta quartics $Q_{\eta_t}$ extend
holomorphically to $t=0$ with value
\begin{equation}\label{eq:sum}
  Q_P(z,w)=Q_1(z)+Q_2(w)\in\Sym^4(V_{D_1}\oplus V_{D_2})^\vee .
\end{equation}
This value is independent of the attachment points and of the smoothing.
\medskip
\item $Q_P$ is nonsingular if and only if $Q_1$ and $Q_2$ are nonsingular.
\medskip
\item If $g\ge3$ and $(C_t,\eta_t)\in U_g$ for $t\ne0$, the Scorza quartics $V(F(C_t,\eta_t))$ and
$V(Q_P)$ are the fibres of a flat family of hypersurfaces over $\Delta$.
\end{enumerate}
\end{proposition}

Here $V_{D_1}\oplus V_{D_2}$ is the dual of
$H^0(C_0,\omega_{C_0})=H^0(D_1,\omega_{D_1})\oplus H^0(D_2,\omega_{D_2})$, the equality holding
since
the residue of a section of $\omega_{C_0}$ at the separating node vanishes.

\begin{proof}
In Cornalba's model~\cite{Co} the separating node is replaced by a bridge
$R\simeq\PP^1$, giving a quasi-stable curve $X=D_1\cup R\cup D_2$. The spin line
bundle $L$ of $P$ restricts to $\eta_1$, $\OO_R(1)$ and $\eta_2$ on the three
components. Its square map vanishes on $R$ and on $D_i$ it is the inclusion
$\eta_i^{2}\simeq\omega_{D_i}\hookrightarrow\omega_{D_i}(p_i)$. Such a spin
structure exists and is unique up to isomorphism~\cite{Co} (see
also~\cite[\S2.3]{FI}).
Since evaluation at the two points where $R$ meets $D_1\cup D_2$ is an isomorphism on $H^0(R,\OO_R(1))$, we have $H^0(X,L)\simeq H^0(D_1,\eta_1)\oplus H^0(D_2,\eta_2)=0$. In particular $P$ is
even.

Let $\Def(P)$ be the smooth versal deformation space of $P$. The map from $\Def(P)$ to the coarse
spin moduli space is locally a quotient by a finite group~\cite[\S\S4--5]{Co}. For $g\ge3$, let $Z$ be the inverse image of $\overline{\Sc}{}_g^+\setminus U_g$, where $\overline{\Sc}{}_g^+$ is Cornalba's compactification~\cite{Co}.
For $g=2$, take $Z$ to be the locus where the node persists. In either case $Z$ is a proper
analytic subgerm of $\Def(P)$. In local coordinates, a line through the origin with direction outside
the tangent cone of $Z$ meets $Z$ only at the origin after shrinking. Its restriction gives the required smoothing.

The relative Jacobian of the stable family extends over the disc as
a family of abelian varieties with central fibre $JD_1\times JD_2$.
The vanishing cycle is separating, so the monodromy on first
homology is trivial. In a symplectic basis adapted to the two
components, the normalized differentials extend to the normalized
differentials on $D_1$ and $D_2$. The period matrix $\Omega(t)$
is holomorphic with $\Omega(0)=\diag(\tau_1,\tau_2)$, where $\tau_i$
is the period matrix of $D_i$~\cite[Proposition~3.1 and
Corollary~3.2]{Fay}.

We check that the characteristic of the smoothing restricts to the
prescribed characteristics. In the adapted basis the characteristic
$\kappa=(\kappa_1,\kappa_2)$ of $\eta_t$ is locally constant and hence
constant on the punctured disc. The theta series at $\Omega(0)$ is
the product of those with characteristics $\kappa_1,\kappa_2$. Its
zero divisor is therefore
\[
  (\Theta[\kappa_1]\times JD_2)\ \cup\
  (JD_1\times\Theta[\kappa_2]).
\]
This is the limit of the smooth-fibre theta divisors. Indeed the
relative theta equation is not identically zero on the central
fibre, so its zero divisor has no vertical component.

Locally on the relative Jacobian, twist the spin line bundle on the
quasi-stable family by a Poincar\'e bundle of multidegree zero.
The exceptional bridge has trivial degree-zero Picard group, so the
twist on $X$ is determined by $\xi=(\xi_1,\xi_2)\in JD_1\times JD_2$.
Evaluation at the two ends of the bridge gives
\[
 h^0(X,L\otimes\xi)=
 h^0(D_1,\eta_1\otimes\xi_1)+h^0(D_2,\eta_2\otimes\xi_2).
\]
By upper semicontinuity the preceding limiting divisor is supported
on $(\Theta_{\eta_1}\times JD_2)\cup(JD_1\times\Theta_{\eta_2})$.
Taking a general slice in each factor gives
$\Theta[\kappa_i]\subseteq\Theta_{\eta_i}$. Both are reduced
irreducible divisors, hence equal. Since a principal polarization
has trivial translation stabilizer, $\kappa_i$ is the characteristic
of $\eta_i$.

At a block diagonal period matrix, the theta series with a direct sum
characteristic factors as $\theta_P(z,w)=\theta_{\eta_1}(z)\,\theta_{\eta_2}(w)$.
Put $A_i=\theta_{\eta_i}(0)$, which is nonzero by Riemann's singularity
theorem. The theta series and its derivatives converge normally near $\Omega(0)$. Hence, after shrinking $\Delta$,
$h^0(C_t,\eta_t)=0$ for $t\ne0$ and the theta quartics $Q_{\eta_t}$ extend
holomorphically to $t=0$, with value the fourth-order term of
\[
  -\log\frac{\theta_P(z,w)}{A_1A_2}
  =-\log\frac{\theta_{\eta_1}(z)}{A_1}-\log\frac{\theta_{\eta_2}(w)}{A_2},
\]
that is $Q_1(z)+Q_2(w)$. This value depends neither on the attachment points
nor on the smoothing. In the unnormalized convention,
$F_{\theta_P}=A_2^2F_{\theta_{\eta_1}}+A_1^2F_{\theta_{\eta_2}}$. This
proves~$(a)$.

Since $dQ_P(z,w)=(dQ_1(z),dQ_2(w))$, the differential of $Q_P$ vanishes at
$(z,w)$ if and only if $dQ_1(z)=0$ and $dQ_2(w)=0$, which proves~$(b)$.

For (c), Corollary~\ref{cor:identification} identifies
$V(F(C_t,\eta_t))$ with $V(Q_{\eta_t})$ on the punctured disc.
The central equation $Q_P$ is nonzero, since it restricts to $Q_i$
on each summand and $Q_i\ne0$ by Proposition~\ref{prop:algebraic}(b).
In a local trivialization write $Q$ for the relative equation and
$t$ for the disc parameter.
If $tb=Qa$, reduction modulo $t$ gives $Q_P\bar a=0$. Since the central projective space is integral,
$Q_P$ is a nonzerodivisor so that $a=ta'$ and cancellation of $t$ gives $b=Qa'$.
Thus the local ring of the hypersurface is torsion-free over the
local ring of the disc and hence flat. The same argument applies
over $t\ne0$, since the equation on each smooth fibre is nonzero.
\end{proof}

\medskip
We can now prove Theorem~A.

\begin{theorem}\label{thm:main} With the previous notation the following statements hold.
\medskip
\begin{enumerate}
\item For every $g\ge1$ the set $N_g^{\sm}$ is a dense Zariski open subset of
$\Sc_g^+$.
\medskip
\item For every $g\ge3$ the set $W_g=N_g^{\sm}\cap U_g$ is a dense Zariski open
subset of $\Sc_g^+$ and the Scorza quartic of every $(C,\eta)\in W_g$ is
smooth. In particular, the theta characteristic of a general even spin curve of
genus $g$ is ineffective and its Scorza quartic is smooth.
\end{enumerate}
\end{theorem}

\begin{proof}
We prove that $N_g^{\sm}\ne\emptyset$ by induction on $g$. For $g=1$ every
$(E,\eta)\in N_1$ lies in $N_1^{\sm}$ by Lemma~\ref{lem:elliptic}. Let $g\ge1$,
take $(D,\eta)\in N_g^{\sm}$ and let $E$ be an elliptic curve with a nonzero
$\varepsilon\in JE[2]$. Let $(C_t,\eta_t)_{t\in\Delta}$ be a spin smoothing, as
in Proposition~\ref{prop:gluing}, of the limiting spin structure on $D\cup_pE$
determined by $\eta$ and $\varepsilon$. Its limit theta quartic is
$Q_\eta(z)+c\,w^4$ with $c\ne0$ by Lemma~\ref{lem:elliptic}, and it is
nonsingular by Proposition~\ref{prop:gluing}(b). Write $Q_t$ for
the extended family including this limiting form at $t=0$.
The locus $\{(t,[v])\in\Delta\times\PP^g:dQ_t(v)=0\}$ is closed
and its projection to $\Delta$ is closed by compactness of $\PP^g$.
The projection omits $0$, so $(C_t,\eta_t)\in N_{g+1}^{\sm}$ for
all sufficiently small $t\ne0$.

The set $N_g^{\sm}$ is Zariski open in $N_g$, as observed at the beginning of
this section, and it is nonempty. Since $\Sc_g^+$ is irreducible,
it is dense, which proves~(1). For $g\ge3$, $W_g$ is the intersection of two
dense Zariski open subsets of the irreducible space $\Sc_g^+$, hence it is a
dense Zariski open subset. By Corollary~\ref{cor:identification},
$V(F(C,\eta))=V(Q_\eta)$ on $U_g$ and this hypersurface is smooth on
$N_g^{\sm}\cap U_g$. This proves~(2).
\end{proof}

\begin{corollary}[The Fermat quartic]\label{cor:fermat}
For every $g\ge3$, the Fermat quartic in $\PP^{g-1}$ is a limit of smooth Scorza quartics of smooth even spin curves of genus $g$. It is not projectively equivalent to the theta quartic of any smooth curve of genus $g$ with an ineffective theta characteristic.
\end{corollary}

\begin{proof}
Let $C_0$ be a chain of $g$ elliptic curves $E_i$, each equipped
with a nonzero two-torsion point $\varepsilon_i$. Insert an exceptional
bridge at each node and let $L$ be the spin bundle restricting to
$\varepsilon_i$ on $E_i$ and to $\OO(1)$ on each bridge. For every
multidegree-zero twist $\xi=(\xi_i)\in\prod_i JE_i$, evaluation at
the ends of the bridges gives
\[
 H^0(X,L\otimes\xi)\simeq
 \bigoplus_{i=1}^g H^0(E_i,\varepsilon_i\otimes\xi_i),
\]
where $X$ is the resulting quasi-stable curve. In particular this
spin structure is even. By the same general-slice argument as in
Proposition~\ref{prop:gluing}, each block of the limiting
characteristic is the characteristic of the corresponding
$\varepsilon_i$.

Since $W_g$ is dense by Theorem~\ref{thm:main}, we may choose a disc
in the versal spin deformation space through the given spin structure
whose punctured disc maps into $W_g$. In an adapted basis the limiting
period matrix is block diagonal. The normalized theta function
factors, so its logarithm is a sum. By Lemma~\ref{lem:elliptic} the
limiting form is
\[
 Q_P=\sum_{i=1}^g c_i z_i^4,\qquad c_1\cdots c_g\ne0.
\]
Rescaling the coordinates by fourth roots of the $c_i$ gives the
Fermat quartic. As in Proposition~\ref{prop:gluing}(c), the nonzero
limiting equation gives a flat family. Its fibres away from the origin
are smooth Scorza quartics by the choice of $W_g$.

The middle catalecticant of $Q_P$ has rank $g$, since its second derivatives span precisely the quadrics $z_1^2,\ldots,z_g^2$. To prove the second assertion, suppose that $Q_\eta$ is proportional to $Q_P$ in some coordinates on $V_C$. Each $z_i$ is then a nonzero canonical form on $C$ and has only finitely many zeros. Since both projections $I_\eta\to C$ are finite, we can choose $(p,q)\in I_\eta$ with $z_i(\omega(p))z_i(\omega(q))\ne0$ for every $i$. Thus
\[
 P_{p,q}Q_P=12\sum_{i=1}^g c_i\,z_i(\omega(p))z_i(\omega(q))\,z_i^2
\]
has rank $g$. On the other hand, $P_{p,q}Q_\eta$ has rank one by Proposition~\ref{prop:polar-property} and, in the hyperelliptic case, Remark~\ref{rem:1.3}. This is a contradiction.
\end{proof}

Degenerations along elliptic trees will be studied in more detail in~\cite{Cottone}.

\section{The locus of singular Scorza quartics}\label{sec:singular}

By Theorem~\ref{thm:main} the theta quartic of a general ineffective spin curve is nonsingular. In this section we study the complementary locus $D_g=N_g\setminus N_g^{\sm}$. We show that it is a nonempty divisor whose components are not contained in the hyperelliptic locus (Proposition~\ref{prop:disc}) and that singular Scorza quartics occur even under the transversality hypotheses of Dolgachev and Kanev in every genus $g\ge3$ (Theorem~\ref{thm:singular}). We conclude with explicit examples in genera three and four (Examples~\ref{ex:nodal} and~\ref{ex:genus4}).

Throughout this section $g\ge3$ and we keep the notation of Section~\ref{sec:back}, denoting points of $C$ by $p$ and $q$. For $(C,\eta)\in N_g$ and $p\in C$ let $D_p$ be the unique effective divisor in $|\eta(p)|$, that is, the fibre over $p$ of the first projection $I_\eta\to C$. Thus $(p,q)\in I_\eta$ if and only if $q\in D_p$, in which case $\widetilde D_{p,q}=D_p-q$ and the canonical form $h_{p,q}$ has divisor $(D_p-q)+(D_q-p)$. As in the proof of Corollary~\ref{cor:identification}, $T_G\colon\Sym^2V_C\to\Sym^2V_C^\vee$ denotes the second polar map of a quartic $G$. Up to a universal constant, it sends $\omega(p)\omega(q)$ to $P_{p,q}G$.

\subsection{A uniqueness criterion}\label{subsec:uniqueness}
The proof of the second part of Corollary~\ref{cor:identification} uses the hypotheses of~\cite[\S9.1]{DK} only to know that $D_p$ is reduced for general $p\in C$ and it uses the theta quartic only through the fact that its second polars at the pairs of $I_\eta$ are nonzero multiples of the squares $h_{p,q}^2$. The same argument gives the following criterion, which allows us to identify Scorza quartics also outside $U_g$ and to verify a candidate quartic only at general pairs.

\begin{lemma}\label{lem:uniqueness}
Let $(C,\eta)\in N_g$ with $C$ nonhyperelliptic and assume that $D_p$ is reduced for a general $p\in C$. Let $F\in\Sym^4V_C^\vee$ be such that, for $p$ in a dense open subset of $C$, $P_{p,q}F$ is a nonzero multiple of $h_{p,q}^2$ for every $q\in D_p$. Then $F$ is a nonzero multiple of $Q_\eta$. In particular $F$ satisfies~\eqref{eq:S} at every pair of $I_\eta$, the solution space of~\eqref{eq:S} is the line spanned by $Q_\eta$ and the Scorza quartic $F(C,\eta)$ is defined and proportional to $F$.
\end{lemma}

\begin{proof}
Let $C^\circ\subset C$ be a dense open subset such that, for every $p\in C^\circ$, $D_p$ is reduced and the assumption on $F$ holds. Let $\mathcal I$ be the set of pairs $i=(p,q)\in I_\eta$ with $p\in C^\circ$ and put $w_i=\omega(p)\omega(q)$ and $h_i=h_{p,q}$. Since $D_p$ consists of $g$ distinct points and $H^0(C,\omega_C(-D_p))\simeq H^0(C,\eta(-p))=0$, the evaluation vectors at the points of $D_p$ form a basis of $V_C$. Exactly as in the proof of Corollary~\ref{cor:identification}, the tensors $w_i$, $i\in\mathcal I$, span $\Sym^2V_C$.

Let $G$ be a solution of~\eqref{eq:S} and write $T_G(w_i)=\lambda_iT_F(w_i)$ with $\lambda_i\in\C$, $i\in\mathcal I$. Symmetry of the polarizations of $G$ and $F$ gives
\[
 (\lambda_i-\lambda_j)\langle T_F(w_i),w_j\rangle=0 .
\]
For fixed $i$, the pairing with $j=(s,t)$ vanishes precisely when $h_i$ vanishes at $s$ or at $t$, which happens only for finitely many $j$ since both projections $I_\eta\to C$ have finite fibres. As $\mathcal I$ is infinite, any two indices pair nontrivially with a third one so that all the $\lambda_i$ coincide. The spanning property gives $T_G=\lambda T_F$ and hence $G=\lambda F$. Applying this to $G=Q_\eta$, which is a nonzero solution of~\eqref{eq:S} by Proposition~\ref{prop:polar-property}, we obtain $Q_\eta=\lambda F$ with $\lambda\ne0$. Thus $F$ satisfies~\eqref{eq:S} even at the remaining pairs of $I_\eta$, and every solution of~\eqref{eq:S} is a multiple of $F$.
\end{proof}

\begin{remark}\label{rem:Inreduced} By the proof of Corollary~\ref{cor:identification}, the assumption on $D_p$ holds whenever $I_\eta$ is reduced, that is, under hypothesis~(A3) of~\cite[\S9.1]{DK}. In particular it holds on $U_g$.
Conversely, the Cartier divisor $I_\eta$ is Cohen--Macaulay of pure dimension one. Since the first projection $\pi$ is finite, every component dominates $C$. Thus $\pi_*\OO_{I_\eta}$ is torsion-free and hence locally free on the smooth curve $C$. If $D_p$ is reduced for general $p$, then $\pi$ is \'etale over a dense open subset of $C$. Hence $I_\eta$ is generically reduced and, having no embedded points, is reduced. Thus the assumption on $D_p$ in Lemma~\ref{lem:uniqueness} is equivalent to~(A3).
\end{remark}

\subsection{The discriminant divisor}\label{subsec:disc}
Let $\mathcal N_g$ be the open substack of ineffective pairs in the moduli stack of smooth even spin curves of genus~$g$~\cite{Co}. It is a smooth irreducible Deligne--Mumford stack with coarse moduli space $N_g$. Let $\EE$ be its Hodge bundle and put $\lambda=c_1(\det\EE)$. By Proposition~\ref{prop:algebraic}, applied to an \'etale atlas $B\to\mathcal N_g$, the theta quartics form an algebraic section of $\Sym^4\EE_B$ whose value at $b\in B$ is $Q_{\eta_b}$. Since $Q_\eta$ is intrinsic, hence compatible with isomorphisms of spin curves and $B\times_{\mathcal N_g}B$ is reduced, the two pullbacks of this section to $B\times_{\mathcal N_g}B$ coincide. It therefore descends to an algebraic section $Q$ of $\Sym^4\EE$ over $\mathcal N_g$.

For a quartic form $G$ in $g$ variables let $\operatorname{Disc}(G)$ be its discriminant, a constant multiple of the resultant of the $g$ cubic first derivatives of $G$. It is a homogeneous polynomial of degree $g\,3^{g-1}$ in the coefficients of $G$ and it vanishes exactly when the first partial derivatives of $G$ have a common projective zero, that is when $G$ is singular in the sense of Section~\ref{sec:degen}. It is a relative invariant: the corresponding character of $GL_g(\C)$ is a power of the determinant and evaluating it on $tI_g$, which acts on quartics by $t^4$, gives
\[
 \operatorname{Disc}(G\circ A)=\det(A)^{4\cdot3^{g-1}}\operatorname{Disc}(G)\qquad(A\in GL_g(\C))
\]
(see also~\cite[(2.2.3)--(2.2.4)]{Saito}). Consequently $\operatorname{Disc}(Q)$ is a section of $(\det\EE)^{\otimes4\cdot3^{g-1}}$. Let $\mathcal D_g$ be its zero scheme on $\mathcal N_g$. Its reduced image in $N_g$ is the locus $D_g=N_g\setminus N_g^{\sm}$ of ineffective spin curves with singular theta quartic.

We first establish two properties common to all ineffective hyperelliptic spin curves.

\begin{proposition}\label{prop:hypcat}
Let $C$ be a smooth hyperelliptic curve of genus $g\ge3$ and $\eta$ an ineffective theta characteristic on $C$. Then $D_p$ is reduced for general $p\in C$ and the middle catalecticant
\[
 T_{Q_\eta}\colon\Sym^2 V_C\longrightarrow\Sym^2 V_C^\vee
\]
is an isomorphism.
\end{proposition}

\begin{proof}
Let $\iota$ be the hyperelliptic involution, $H$ the fibre class and $p_0$ a ramification point. Since $p+\iota(p)\sim H$ for every $p\in C$, we have
$\iota^*\eta\simeq\OO_C((g-1)H)\otimes\eta^{-1}\simeq\eta$.
Thus the unique divisor $D_{p_0}\in|\eta(p_0)|$ is invariant under $\iota$. It omits $p_0$ by ineffectivity and contains no fibre, since $h^0(C,\eta(p_0))=1$. It therefore consists of $g$ distinct ramification points $p_1,\ldots,p_g$. Reducedness of the general fibre follows by openness for the finite flat map $I_\eta\to C$.

Put $A=p_0+\cdots+p_g$. Since $2p_i\sim H$ for every $i$, we have $\eta\simeq\OO_C(A-H)$ and $D_{p_i}=A-p_i$. For $0\leq i\leq g$, choose a local parameter at $p_i$ and let $v_i=\omega(p_i)\in V_C$ be the corresponding nonzero evaluation vector. For $0\leq i<j \leq g$ we have $p_j\in D_{p_i}$ and
\[
 \operatorname{div}(h_{p_i,p_j})=2(A-p_i-p_j).
\]
Put $h_{ij}=h_{p_i,p_j}$. For $k<l$ we obtain
\[
 \langle h_{ij}^2,v_kv_l\rangle=h_{ij}(v_k)h_{ij}(v_l)\ne0
 \quad\Longleftrightarrow\quad (i,j)=(k,l).
\]
Thus the $\binom{g+1}{2}$ squares $h_{ij}^2$ form a basis of $\Sym^2 V_C^\vee$. By Remark~\ref{rem:1.3}, each is a nonzero multiple of $T_{Q_\eta}(v_iv_j)$, proving the assertion.
\end{proof}

The following hyperelliptic example provides points of $D_g$ in every genus.

\begin{lemma}\label{lem:hyperelliptic}
Let $C_g$ be the smooth projective model of $y^2=x^{2g+2}-1$, let $H$ be the hyperelliptic fibre class and let $D_A$ and $D_B$ be the sums of the ramification points of $x$ lying above $x^{g+1}=1$ and $x^{g+1}=-1$, respectively. Then $\eta_g=\OO_{C_g}(D_A-H)$ is an ineffective theta characteristic. In the coordinates given by the basis $z_j=x^{j-1}dx/y$, $j=1,\ldots,g$, of $H^0(C_g,\omega_{C_g})$, the theta quartic $Q_{\eta_g}$ is singular along two disjoint linear spaces of dimension $m-1$, spanned respectively by the first and the last $m$ coordinate points, where $m=\lfloor(g+1)/3\rfloor$. In particular $(C_g,\eta_g)\in D_g$.
\end{lemma}

\begin{proof}
We have $2D_A\sim(g+1)H$ and $K_{C_g}\sim(g-1)H$, giving $\eta_g^{2}\simeq\omega_{C_g}$. For $p\in D_A$, put $D=D_A-p$. A differential $P(x)\,dx/y$, with $\deg P\le g-1$, vanishing at the $g$ points of $D$ is zero, since $P$ then vanishes at their $g$ distinct $x$-coordinates. Riemann--Roch gives $h^0(D)=1$. Since $H\sim2p$, we have $\eta_g\simeq\OO_{C_g}(D-p)$, and the unique effective divisor in $|D|$, namely $D$, does not contain $p$. Hence $h^0(\eta_g)=h^0(D-p)=0$.

Let $\zeta$ be a primitive $(2g+2)$th root of unity. The automorphism $\sigma(x,y)=(\zeta x,y)$ interchanges $D_A$ and $D_B$ and preserves $\eta_g$, since $D_A-D_B$ is the divisor of $(x^{g+1}-1)/y$. The last paragraph of the proof of Proposition~\ref{prop:polar-property} does not use that the curve is not hyperelliptic, so that $Q_{\eta_g}$ is invariant under $\sigma$. As $\sigma^*z_j=\zeta^jz_j$, a monomial $\prod_jz_j^{a_j}$ can occur in $Q_{\eta_g}$ only if its weight $\sum_jja_j$ is divisible by $2g+2$.
Every quartic monomial has weight between $4$ and $4g<2(2g+2)$.
Hence the only possible weight is $2g+2$. A monomial contributing to
a first derivative on the span of the first $m$ coordinate points
would have weight at most $3m+g<2g+2$. Replacing $j$ by $g+1-j$ in
a quartic monomial of weight $2g+2$ preserves its weight. The same
bound therefore excludes contributions on the span of the last $m$
coordinate points. The two spans are disjoint since $2m\le g$.
\end{proof}

The theta quartic of Lemma~\ref{lem:hyperelliptic} is singular and has invertible middle catalecticant by Proposition~\ref{prop:hypcat}. The Fermat quartic of Corollary~\ref{cor:fermat} is smooth and has middle catalecticant of rank $g$. Both belong to the closure of the locus of smooth Scorza quartics in the projective space of quartic forms. Indeed, for the hyperelliptic example this follows from the density of $W_g$ and the regularity of $[Q]$ near $(C_g,\eta_g)$ in a local trivialization of the Hodge bundle on an \'etale chart (Proposition~\ref{prop:algebraic}). Thus, even in this closure, neither smoothness nor invertibility of the middle catalecticant implies the other.

\begin{proposition}\label{prop:disc}
The locus $\mathcal D_g$ is a nonempty effective Cartier divisor of class $4\cdot 3^{g-1}\lambda$ on $\mathcal N_g$. The locus $D_g$ has pure codimension one in $N_g$ and every irreducible component of $D_g$ meets the nonhyperelliptic locus in a dense open subset.
\end{proposition}

\begin{proof}
By Theorem~\ref{thm:main}(1) the open set $N_g^{\sm}$ is dense, so that the section $\operatorname{Disc}(Q)$ of $(\det\EE)^{\otimes4\cdot3^{g-1}}$ is nonzero at the generic point of the smooth irreducible stack $\mathcal N_g$. Its zero scheme $\mathcal D_g$ is consequently an effective Cartier divisor with the stated class, counted with vanishing multiplicities, and it is nonempty by Lemma~\ref{lem:hyperelliptic}. Since the coarse moduli map is \'etale locally a quotient by a finite group~\cite[\S\S4--5]{Co}, $D_g$ has pure codimension one in $N_g$.

The hyperelliptic locus has dimension $2g-1$ in the $(3g-3)$-dimensional moduli space of curves and the map forgetting the spin structure has finite fibres. For $g\ge4$ its inverse image in $N_g$ has codimension at least two, so it contains no component of $D_g$.

For $g=3$ the ineffective hyperelliptic spin locus is an irreducible
divisor in $N_3$. Indeed, the proof of Proposition~\ref{prop:hypcat}
writes each such characteristic as $\OO_C(A-H)$, with $A$ the sum of
four distinct ramification points. Conversely any such $A$ works, by
the argument in the first paragraph of the proof of
Lemma~\ref{lem:hyperelliptic}, which uses only distinctness of the
branch points. Thus the irreducible configuration space of eight
ordered branch points on $\PP^1$ maps onto this locus by taking the
first four points for $A$ (see also~\cite[Chapter~VIII]{DO}).
It suffices to find one point of this locus with nonsingular theta
quartic.

Choose $(D,\eta_D)\in N_2^{\sm}$ as in Theorem~\ref{thm:main}(1), and an elliptic curve $E$ with $0\ne\varepsilon\in JE[2]$. Identify a Weierstrass point of $D$ with the origin of $E$. Choose local parameters $u,v$ odd under the hyperelliptic involution and inversion, respectively, by replacing a parameter $w$ by $(w-\iota^*w)/2$ for the relevant involution $\iota$. In invariant coordinate discs perform analytic plumbing by identifying the annuli via $v=t/u$, leaving the complements unchanged. The two involutions agree on the overlap and define an involution on the smooth genus-three fibre. It acts freely on the annulus and has $5+3=8$ fixed points elsewhere. Riemann--Hurwitz gives a quotient of genus zero.

In the homology basis inherited from the two components the period matrices converge to the block sum of the two period matrices~\cite[Corollary~3.2]{Fay}. On the smooth fibres take the direct sum characteristic of $\eta_D$ and $\varepsilon$. The limiting theta constant is the product of two nonzero theta constants. The calculation in Proposition~\ref{prop:gluing}(a) gives the limit $Q_{\eta_D}(z)+c w^4$ with $c\ne0$. Its gradient has no projective zero. Hence the nearby hyperelliptic fibres carry ineffective theta characteristics with nonsingular theta quartic. Thus the hyperelliptic divisor is not a component of $D_3$.
\end{proof}

By Proposition~\ref{prop:polar-property} and Remark~\ref{rem:1.3}, $Q_\eta\ne0$ for every $(C,\eta)\in N_g$. Thus $V(Q_\eta)$ is a singular quartic hypersurface for every $(C,\eta)\in D_g$, and by Corollary~\ref{cor:identification} it is the Scorza quartic of $(C,\eta)$ whenever the solution space of~\eqref{eq:S} is one-dimensional and $C$ is not hyperelliptic.

\begin{theorem}\label{thm:singular}
Let $g\ge3$ and let $Z$ be an irreducible component of $D_g$ meeting the hyperelliptic locus. The general point of $Z$ represents a smooth nonhyperelliptic spin curve $(C,\eta)$ satisfying conditions (A1)--(A3) of~\cite[\S9.1]{DK}. Its singular theta quartic $Q_\eta$ spans the solution space of~\eqref{eq:S}. In particular, singular Scorza quartics satisfying these transversality conditions occur in every genus $g\ge3$.
\end{theorem}

\begin{proof}
The condition that $D_p$ be reduced for general $p$ is open on $\mathcal N_g$. Indeed, on a family of pointed ineffective spin curves, Riemann--Roch and $h^0(\eta(-p))=0$ give $h^0(\eta(p))=1$ and $h^1(\eta(p))=0$ on every fibre. By cohomology and base change the unique divisors $D_p$ form a relative effective divisor, finite and flat of degree $g$ over the pointed base, and reducedness of its fibres is an open condition. The projection forgetting $p$ is smooth, hence open, and on each smooth connected curve a nonempty open set of points is dense.

The section $Q$ induces a morphism $\Sym^2\EE^\vee\to\Sym^2\EE$ with
fibre $T_{Q_\eta}$. Nonvanishing of its determinant is also open.
Both open conditions are invariant under isomorphism and descend to
$N_g$. By Proposition~\ref{prop:hypcat} both hold at any hyperelliptic
point of $Z$, hence on a common open neighbourhood of such a point.
By Proposition~\ref{prop:disc} the nonhyperelliptic points of $Z$ in
this neighbourhood form a dense open subset of $Z$. There (A3)
holds by Remark~\ref{rem:Inreduced}, and
Proposition~\ref{prop:polar-property} and Lemma~\ref{lem:uniqueness}
show that $Q_\eta$ spans the solution space of~\eqref{eq:S}. It is
singular by definition of $D_g$.

For any such spin curve, the tensors $\omega(p)\omega(q)$ with $(p,q)\in I_\eta$ span $\Sym^2 V_C$ by the proof of Lemma~\ref{lem:uniqueness}. By Proposition~\ref{prop:polar-property}, their images under $T_{Q_\eta}$ are nonzero multiples of $h_{p,q}^2$. Hence these squares span $\Sym^2 V_C^\vee$, which is precisely (A2),
since no nonzero quadric on $\PP(V_C^\vee)$ vanishes on all the faces. Moreover,
\[
 [\omega(p)\omega(q)]=[T_{Q_\eta}^{-1}(h_{p,q}^2)] .
\]
Unique factorization and the canonical embedding recover the unordered pair $\{p,q\}$ from the face. Since $I_\eta$ is symmetric and disjoint from the diagonal, the two orderings give exactly the two points over a general face, proving~(A1).
The existence of such a component $Z$ in every genus follows from Lemma~\ref{lem:hyperelliptic}.
\end{proof}

This proof leaves open whether every component of $D_g$ meets the locus where $I_\eta$ is reduced and $T_{Q_\eta}$ is invertible. We do not claim that $I_\eta$ is smooth at the general point of $Z$.

\subsection{Explicit examples}\label{subsec:examples}
In both examples below the underlying curve $C$ is smooth and nonhyperelliptic, $D_p$ is reduced for general $p\in C$ and we exhibit a quartic $F$ such that $P_{p,q}F$ is a nonzero multiple of $h_{p,q}^2$ for general $p\in C$ and every $q\in D_p$. By Lemma~\ref{lem:uniqueness}, $F$ is then proportional to $Q_\eta$ and spans the full space of solutions of~\eqref{eq:S}, so that $V(F)$ is the Scorza quartic of $(C,\eta)$. Both quartics are singular, so that $(C,\eta)\in D_g$. The genus-three example comes from the classical plane Scorza map and satisfies (A1)--(A3). In genus four only (A3) holds and the middle catalecticant has a one-dimensional kernel.

\begin{example}[An irreducible nodal quartic in the plane]\label{ex:nodal}
In coordinates $x,y,z$ take
\[
 F=x^4+y^4+3x^2y^2+3(x^2+y^2)z^2.
\]
The point $[0:0:1]$ is an ordinary node with tangent cone $3(x^2+y^2)$.
The binary quartic $x^4+3x^2y^2+y^4$ has four simple roots, disjoint from the zeros of $x^2+y^2$.
On $y=1$ the equation expresses $z^2$ as a rational function of $x$
with simple zeros, hence not a square in $\C(x)$. The coefficients
are coprime and $y$ does not divide $F$, so $F$ is irreducible.
The derivative in $z$ shows that any further singular point would have either $z=0$ or $x^2+y^2=0$.
The same two binary forms exclude both cases away from the node.

For a ternary quartic $F$ let $S(F)$ be its Aronhold covariant, given at $p$ by the Aronhold invariant of
the polar cubic $P_pF$. In coordinates $u,v,w$ for $p$, its zero locus here is
\[
 C:\ u^4+v^4+w^4-u^2v^2-3(u^2+v^2)w^2=0 .
\]
Here is a reproducible polynomial check. For $f=uF_x+vF_y+wF_z$ put $H_i=\operatorname{Hess}(\partial_i f)$, $i=x,y,z$.
Delete the last row and column of the skew matrix
\[
 \begin{pmatrix}0&H_z&-H_y\\-H_z&0&H_x\\H_y&-H_x&0\end{pmatrix}.
\]
The Pfaffian of the resulting $8\times8$ matrix is $20736$ times the displayed equation of $C$.
The Pfaffian formula for the Aronhold invariant is~\cite[Theorem~3.1]{Ott}.
Twice the equation of $C$ is the quadratic form on $(u^2,v^2,w^2)$ with matrix
\[
 M=\begin{pmatrix}2&-1&-3\\-1&2&-3\\-3&-3&2\end{pmatrix}.
\]
Its principal minors of orders $1,2,3$ are $(2,2,2)$, $(3,-5,-5)$ and $-48$, respectively.
At a projective singular point the squares of the nonzero coordinates would be in the kernel
of the corresponding principal submatrix. Hence $C$ is smooth. The plane is then the canonical space of $C$, so that $V_C=\C^3$ and $\omega(p)$ is a coordinate vector of $p$.

Since $C=S(F)$ is smooth, by~\cite[Theorem~7.6]{DK} there is a unique even theta characteristic $\eta$ on $C$ with
\[
 I_\eta=\{(p,q)\in C\times C:\ \rank P_{p,q}F=1\}.
\]
This specifies the spin structure explicitly by its correspondence. It is ineffective because a smooth
plane quartic has no $g^1_2$.

For general $p\in C$ the cubic $P_pF$ is smooth.
Indeed, take $p=[1:r:0]$ with $r^4-r^2+1=0$. Its polar has equation
\[
 b(x,y)+6(x+ry)z^2,\qquad b=4x^3+6rx^2y+6xy^2+4ry^3 .
\]
The binary discriminant of $b$ is $1296r^2$, and $b(-r,1)=2r(r^2-1)\ne0$.
These identities exclude singularities on $z=0$ and on $x+ry=0$, respectively, with
$[0:0:1]$ smooth by direct differentiation. Thus the general polar is a smooth cubic with
vanishing Aronhold invariant and is projectively equivalent to a Fermat cubic.
In diagonalizing coordinates it has three rank-one polar conics, one at each coordinate point.
By the plane Scorza correspondence~\cite[Lemma~7.5 and Theorem~7.6]{DK}, the three points form the reduced divisor $D_p$.
The double line $P_{p,q}F$ corresponding to $q\in D_p$ joins the other two points of $D_p$, so it is a nonzero multiple of $h_{p,q}^2$.
Lemma~\ref{lem:uniqueness} now shows that $F$ is proportional to $Q_\eta$ and spans the solution space of~\eqref{eq:S}.
In the basis $\partial_x^2,\partial_y^2,\partial_z^2,
\partial_x\partial_y,\partial_x\partial_z,\partial_y\partial_z$,
the fourth-derivative pairing associated with $T_F$
has diagonal blocks
\[
 12\begin{pmatrix}2&1&1\\1&2&1\\1&1&0\end{pmatrix},\qquad 12I_3 .
\]
In particular the middle catalecticant $T_F$ has full rank.
The reduced general fibre gives (A3) by Remark~\ref{rem:Inreduced}. Since $T_F$ is invertible, the argument in the proof of Theorem~\ref{thm:singular} gives (A1) and (A2) as well. We now verify the stronger assertion that $I_\eta$ is smooth, as required in~\cite[\S1.2]{TZspin}.

For a line $\ell x+my+nz=0$, the conic tensor sent by $T_F$ to
$(\ell x+my+nz)^2$ is represented, up to scale, by the symmetric matrix
\[
 B=\begin{pmatrix}
 \ell^2-m^2+n^2&\ell m&\ell n\\
 \ell m&m^2-\ell^2+n^2&mn\\
 \ell n&mn&\ell^2+m^2-3n^2
 \end{pmatrix}.
\]
Indeed, $\frac1{12}\sum_{ij} B_{ij}\partial_i\partial_j F=(\ell x+my+nz)^2$.
Writing $d=-\det B$, we obtain the plane sextic $\Gamma$ with equation
\[
 d=\ell^6+m^6-4(\ell^4+m^4)n^2+3\ell^2m^2n^2+3n^6=0.
\]
There is no singular point on $n=0$, as is clear from the first two partial derivatives. On $n=1$ put $X=\ell^2$, $Y=m^2$. At the origin $d=3$. If exactly one coordinate is nonzero, criticality forces its square to be $8/3$, giving $d=3-256/27$. Otherwise criticality gives
\[
 3X^2-8X+3Y=3Y^2-8Y+3X=0.
\]
Subtraction gives $(X-Y)(3(X+Y)-11)=0$. In the first case $X=Y=5/3$ and $d=3-125/27$. In the second, writing $S=X+Y=11/3$, we get
$d=S^3-4S^2+3+(11-3S)XY=3-121/27$. None of these values vanishes.
Thus $\Gamma$ is smooth and hence irreducible.

At every point of $\Gamma$ the matrix $B$ has rank two, since
rank at most one would make every derivative
of its determinant vanish. Such a conic factors into two distinct lines, or equivalently
determines an unordered pair of points $p,q$ in the original plane.
By Proposition~\ref{prop:polar-property}, for $(p,q)\in I_\eta$ the second polar $P_{p,q}F$ is a nonzero multiple of $h_{p,q}^2$. Writing $h_{p,q}=\ell x+my+nz$, invertibility of $T_F$ shows that $B$ is proportional to $\omega(p)\omega(q)$, so that $h_{p,q}\in\Gamma$.
This is the face map $I_\eta\to\Gamma$, $(p,q)\mapsto h_{p,q}$, sending a pair to the face of the polyhedron $D_p$ opposite to $q$ in the sense of~\cite[(7.1.2)]{DK}.
It has finite fibres because the factorization of $B$ is unique up to order.
Its image is closed of dimension one and therefore equals $\Gamma$, which is thus the curve $\Gamma(\eta)$ of faces of~\cite[\S9.1]{DK}.

The multiplication map $\PP(V_C)\times\PP(V_C)\to\PP(\Sym^2V_C)$ identifies the symmetric square of the plane with the locus of conics of rank at most two. Indeed, the induced map is finite and birational by factorization, and the determinant hypersurface is normal since its singular locus has codimension two in it. Over rank two, ordering the factors is therefore a finite \'etale double cover. The map $[h]\mapsto[T_F^{-1}(h^2)]$ is a closed immersion, being a Veronese embedding followed by a projective isomorphism. Pulling back the ordering cover along its restriction to $\Gamma$ gives a smooth closed subscheme of $\PP(V_C)\times\PP(V_C)$. Surjectivity of the face map and symmetry of $I_\eta$ show that the two schemes have the same closed points. Since both are reduced, they coincide. It follows that $I_\eta$ is smooth.
\end{example}

\begin{example}[A reducible quartic surface in genus four]\label{ex:genus4}
In $\PP^1_x\times\PP^1_t$ let $C$ be the closure of $t^3=(x^3-1)/(x^3+1)$.
The zeros and poles of the right-hand side are simple and disjoint, and the three points above $x=\infty$
are unramified. The curve is smooth of bidegree $(3,3)$, with very ample canonical bundle
$K_C=\OO_C(1,1)$. Write $H_x,H_t$ for the two fibre classes and put $\eta=\OO_C(-1,2)$.
The divisor of zeros of $t^3$ is three times the fibre $t=0$ and
is also the sum of the three $x$-fibres over $x^3=1$. Hence
$3H_t\sim3H_x$, so $2\eta\sim K_C$ in additive notation.
Restriction from the surface gives
\[
 0\longrightarrow\OO(-4,-1)\longrightarrow\OO(-1,2)\longrightarrow\eta\longrightarrow0.
\]
The first term has vanishing $H^1$ and the middle term has vanishing $H^0$, hence $h^0(\eta)=0$.

Use canonical coordinates $[a:b:c:d]=[1:x:t:xt]$ on the affine chart of the Segre embedding.
The Scorza quartic of this pair is
\[
 F=a^2d^2+4abcd+b^2c^2
  =\big(ad+(2+\sqrt3)bc\big)\big(ad+(2-\sqrt3)bc\big).
\]
To check it, let $p=(x,t)$ be general and let $r,s$ vary over the two nontrivial cube roots of unity.
The four points $(rx,st)$ form $D_p$. Indeed, take the two $t$-fibres at the values different
from $t$ in $\{t,\zeta t,\zeta^2t\}$, where $\zeta$ is a primitive cube root of unity, and subtract the two points in the $x$-fibre other than $p$.
The resulting reduced divisor represents $2H_t-H_x+p=\eta(p)$.

For $q=(rx,st)$ the plane through the other three points of $D_p$ cuts the Segre quadric in
the rulings at $r^2x$ and $s^2t$. Its linear equation is
\[
 L=d-s^2t b-r^2x c+r^2s^2xt a .
\]
Those three points are noncollinear, so $h_{p,q}$ is proportional to $L$.
Direct differentiation with $\omega(p)=(1,x,t,xt)$ and $\omega(q)=(1,rx,st,rsxt)$ gives
\[
 \partial_{\omega(p)}\partial_{\omega(q)} F=2L^2 .
\]
This identity uses only $1+r+r^2=1+s+s^2=0$. Lemma~\ref{lem:uniqueness} now shows that $F$ is proportional to $Q_\eta$ and that the solution space of~\eqref{eq:S} is the line spanned by $F$.
Both quadric factors are smooth. The reduced singular locus of their union is their intersection
$ad=bc=0$, the union of four coordinate lines.

By Remark~\ref{rem:Inreduced}, $I_\eta$ is reduced, so (A3) holds. Every component dominates $C$, and the description of the general fibre identifies $I_\eta$ scheme-theoretically with the reduced union of the graphs of the four automorphisms $(x,t)\mapsto(rx,st)$. For fixed $r$ the two graphs meet over $t=0$ and $t=\infty$, so $I_\eta$ is singular.

Let $R=V(ad-bc)$. The form $L$ defines the tangent plane to $R$ at $(u,v)=(r^2x,s^2t)$. As $(x,t)$ varies, these points sweep out $C$. Thus $\Gamma(\eta)$ is the image of $C$ under the polarity of $R$ and lies on the dual quadric, violating (A2). The tangent plane determines $(u,v)$ uniquely. Over a general such plane the ordered pairs are exactly
\[
 (p,q)=\big((ru,sv),(r^2u,s^2v)\big),\qquad
 r,s\in\{\zeta,\zeta^2\}.
\]
These four pairs are distinct, and replacing $(r,s)$ by $(r^{-1},s^{-1})$ reverses their order. Hence $2d(\eta)=4$ by~\cite[(7.1.4)]{DK}, violating (A1). Over special points the fibre may contain fewer distinct pairs because the graphs intersect.

Finally, the four pure second derivatives span the coordinate squares, and the mixed derivatives span $ab,ac,bd,cd,ad+bc$. Thus $T_F$ has rank nine and its kernel is generated by $\partial_a\partial_d-\partial_b\partial_c$. This relation gives precisely the equation of the dual quadric containing the faces.
Thus $(C,\eta)\notin U_4$, although its Scorza quartic is uniquely determined by~\eqref{eq:S} up to scale.

The substitution $y=t(x^3+1)$ identifies this example with the case
$A=x^3-1$, $B=x^3+1$ of~\cite[Theorem~5.1]{Cottone_Russo}. Indeed,
\[
 y^3=A(x)B(x)^2,\qquad
 \kappa\sim (t=0)+(t=\infty)-H_x\sim 2H_t-H_x\sim\eta,
\]
since the six ramification points of the map $x$ are the two
reduced fibres of $t$ displayed above. The deck transformation $t\mapsto\zeta t$
acts on $[a:b:c:d]$ by $[a:b:\zeta c:\zeta d]$. Its two
projective eigenspaces are the skew lines $a=b=0$ and $c=d=0$,
two of the four lines in the singular locus.
\end{example}

\noindent\textbf{AI usage statement.} AI was used for exploratory
computations, bibliographic searches, checking proofs, and drafting
and editing the text. The authors take full responsibility for the
contents.

\end{document}